\documentclass[11pt,a4paper]{article}
\usepackage[textwidth=143mm,textheight=218mm,centering,a4paper]{geometry}
\usepackage{amsmath,amssymb,amsthm}
\ifdefined\XeTeXversion
  \DeclareFontShape{TU}{lmr}{m}{n}{<->"[lmroman10-regular]:mapping=tex-text;"}{}
  \DeclareFontShape{TU}{lmr}{b}{n}{<->"[lmroman10-bold]:mapping=tex-text;"}{}
  \DeclareFontShape{TU}{lmr}{bx}{n}{<->"[lmroman10-bold]:mapping=tex-text;"}{}
  \DeclareFontShape{TU}{lmss}{m}{n}{<->"[lmsans10-regular]:mapping=tex-text;"}{}
  \DeclareFontShape{TU}{lmr}{m}{it}{<->"[lmroman10-italic]:mapping=tex-text;"}{}
\fi
\DeclareFontShape{OMX}{cmex}{m}{n}{<->cmex10}{}
\DeclareFontShape{OMS}{cmsy}{m}{n}{<-7.5>cmsy7<7.5-9>cmsy8<9->cmsy10}{}
\usepackage[hidelinks]{hyperref}
\newtheorem{theorem}{Theorem}[section]
\numberwithin{equation}{section}
\newtheorem{lemma}[theorem]{Lemma}
\newtheorem{proposition}[theorem]{Proposition}
\newtheorem{corollary}[theorem]{Corollary}
\theoremstyle{remark}

\hypersetup{pdftitle={Quantitative Propagation of Chaos for the Parabolic--Parabolic Keller--Segel System with an Algebraic Time Cutoff},pdfauthor={AAA and BBB}}
\newcommand{\R}{\mathbb R}
\newcommand{\E}{\mathbb E}
\newcommand{\Prb}{\mathbb P}

\newcommand{\code}[1]{\textnormal{\small\sffamily\let\oldus\_\def\_{\oldus\allowbreak}#1}}
\title{Quantitative Propagation of Chaos for the Parabolic--Parabolic Keller--Segel System with an Algebraic Time Cutoff}
\author{Jingyuan Hu, Yueying Yang, Li Chen and Zhiwen Zhang}
\date{}
\begin{document}
\maketitle

\begin{abstract}
We consider the fully connected Brownian particle approximation of the parabolic--parabolic Keller--Segel system in dimension \(d\ge2\). At time \(t\), a particle samples the signal generated by the other trajectories, or by all trajectories including its own, up to time \((t-\varepsilon)_+\). On each fixed interval of regularity of the continuum solution we prove quantitative propagation of chaos for an algebraic time cutoff \(\varepsilon=N^{-\beta}\), \(0<\beta<1/(d+1)\). Under synchronous coupling the maximum trajectory error has \(L^p\) order at most \(N^{-\beta/2}+N^{-[1-(d+1)\beta]/2}\) for each finite \(p\). Every strictly smaller error exponent holds with a failure probability of arbitrarily high algebraic order. The proof compares heat-smoothed empirical densities before comparing trajectories. The semigroup property leaves an integrable time kernel in the stability inequality, and independence of the Brownian drivers gives a uniform estimate on the stochastic convolution. At a positive cutoff the self-history term is negligible in the stated range. With zero cutoff its absolute time integral diverges along a Brownian trajectory.
\end{abstract}


\section{Introduction}

We study the approximation of a diffusing population and its chemical signal on the whole space \(\R^d\), \(d\ge2\). Patlak's biased random walk \cite{Patlak} gave a microscopic description of directed motion. In the aggregation model of Keller and Segel \cite{KS70,KS71}, the population itself produces the chemical that directs its motion. We retain the diffusion time of the chemical. In units for which both diffusion coefficients are one, the equations for the density \(\rho\) and concentration \(c\) are
\begin{equation}\label{KS}
 \partial_t\rho=\Delta\rho-\chi\nabla\!\cdot(\rho\nabla c),\qquad
 \partial_t c=\Delta c-\lambda c+\rho .
\end{equation}
The chemotactic sensitivity \(\chi>0\) and the chemical degradation rate \(\lambda\ge0\) are fixed constants. The initial values are a probability density \(\rho_0\) and a concentration \(c_0\). Write \(P_t f=G_t*f\) for the heat semigroup, where
\[
 G_t(x)=(4\pi t)^{-d/2}\exp(-|x|^2/(4t)),\qquad t>0 .
\]
We set \(P_0 f=f\) and use the same convolution convention for measures. Define the continuum drift by \(b(t,x)=\chi\nabla c(t,x)\), and write \(\rho_t=\rho(t,\cdot)\) and \(b(t)=b(t,\cdot)\) for the corresponding spatial fields. Solving the concentration equation in \eqref{KS} gives
\begin{equation}\label{b}
 b(t,x)=b_{\mathrm{init}}(t,x)+\chi\int_0^t e^{-\lambda(t-r)}
                           \nabla P_{t-r}\rho_r(x)\,dr ,
 \qquad b_{\mathrm{init}}(t)=\chi e^{-\lambda t}P_t\nabla c_0 .
\end{equation}
Here \(b_{\mathrm{init}}\) is the drift generated by the initial concentration \(c_0\). The signal sampled at a present location contains contributions from past source locations. The short-time part of this integral is mildly singular for a bounded density but can be much larger for a point source.

For the microscopic system take independent standard \(d\)-dimensional Brownian motions \(B_1,\ldots,B_N\) and independent initial positions \(\xi_1,\ldots,\xi_N\) of density \(\rho_0\), independent of the motions. Let \(\Prb\) denote the joint law of these positions and motions, and let \(\E\) denote expectation under this law. Throughout \(N\ge2\). For a time cutoff \(\varepsilon>0\), set
\begin{equation}\label{pair}
 H_j^\varepsilon(t,x)
 =\chi\int_0^{(t-\varepsilon)_+}e^{-\lambda(t-r)}
                       \nabla G_{t-r}(x-X_j(r))\,dr .
\end{equation}
This is the field of source \(j\). A receiving particle samples it at its present position \(x=X_i(t)\). The positive part is \(s_+=\max\{s,0\}\); the integral vanishes for \(t\le\varepsilon\). The fully connected particle system is
\begin{equation}\label{SDE}
 X_i(t)=\xi_i+\sqrt2 B_i(t)+\int_0^t b_i^N(s,X_i(s))\,ds .
\end{equation}
We consider the two normalizations
\begin{align}
 b_i^N(t,x)&=b_{\mathrm{init}}(t,x)+\frac1N\sum_{j=1}^N H_j^\varepsilon(t,x),
       &&\text{with self-history},\label{inc}\\
 b_i^N(t,x)&=b_{\mathrm{init}}(t,x)+\frac1{N-1}\sum_{j\ne i}H_j^\varepsilon(t,x),
       &&\text{without self-history}.\label{exc}
\end{align}
Each formula defines a separate system; the \(X_j\) on its right are the trajectories produced by that choice. With \(\chi=1\), \eqref{inc} is the time-cutoff system of Chen, Wang and Yang \cite[Eq.~(1.2)]{CWY}. For \(j=i\), the argument of the heat kernel gradient is \(X_i(t)-X_i(r)\). It need not vanish for \(r<t\), even though \(\nabla G_u(0)=0\) for every \(u>0\).

Our reference particles are driven by the continuum signal \eqref{b}, integrated up to the present time:
\begin{equation}\label{ref}
 \bar X_i(t)=\xi_i+\sqrt2 B_i(t)+\int_0^t b(s,\bar X_i(s))\,ds .
\end{equation}
They are independent and have density \(\rho_t\) at time \(t\). The common drivers in \eqref{SDE} and \eqref{ref} specify the coupling in all the trajectory estimates. In the terminology of McKean \cite{McK}, the law of the reference process enters its own drift. Here the drift at \(t\) uses the entire family of earlier marginal laws. Talay and Toma\v{s}evi\'c \cite{TT} developed this probabilistic interpretation in one dimension. Toma\v{s}evi\'c \cite{T} treated the plane, and Toma\v{s}evi\'c and Woessner \cite{TW} studied the nonlinear martingale problem in dimensions \(d\ge3\), under smallness assumptions in these higher-dimensional settings.

\paragraph{Hypotheses on the continuum equation.}
Fix \(T>0\). Assume \(c_0\in W^{2,\infty}(\R^d)\), and let \(\rho\) be a nonnegative probability-density mild solution of \eqref{KS} on \([0,T]\) with drift \eqref{b}. More explicitly, \(\rho\) is measurable, has the specified initial value, and satisfies
\begin{equation}\label{mildrho}
 \rho_t=P_t\rho_0-\int_0^t\nabla\!\cdot P_{t-s}(\rho_s b(s))\,ds .
\end{equation}
For each \(t\in[0,T]\), choose a spatial representative of the drift and denote its least spatial Lipschitz constant by \(L_b(t)\). We assume a finite regularity bound \(R_T\) as follows.
\begin{equation}\label{reg}
 \begin{aligned}
 L_b(t)&=\sup_{\substack{x,y\in\R^d\\x\ne y}}
            \frac{|b(t,x)-b(t,y)|}{|x-y|},\\
 \sup_{0\le t\le T}\big(\|\rho_t\|_\infty+\|b(t)\|_\infty+L_b(t)\big)&\le R_T .
 \end{aligned}
\end{equation}
These assumptions prescribe a regular time interval of the macroscopic equation. For example, a solution there with bounded density and bounded spatial gradient of the density has the required drift regularity by \eqref{b} and \(\|\nabla G_u\|_1\le C u^{-1/2}\). The time interval, the initial data and the bounds in \eqref{reg} are fixed independently of \(N\). All stochastic equations below use the usual Brownian filtration augmented by the initial data, with its usual completion.

\begin{theorem}[Algebraic time cutoff]\label{main}
Assume the continuum hypotheses above on \([0,T]\). For \(N\ge2\) particles, choose the time cutoff \(\varepsilon\) in \eqref{pair} with exponent \(\beta\) and define the convergence exponent \(r(\beta)\) by
\[
 0<\beta<\frac1{d+1},\qquad \varepsilon=N^{-\beta},\qquad
 r(\beta)=\min\left\{\frac{\beta}{2},\frac{1-(d+1)\beta}{2}\right\}.
\]
Let \(X_i\) solve \eqref{SDE} with drift \eqref{inc} or \eqref{exc}, and let \(\bar X_i\) solve \eqref{ref} with the same initial position and Brownian motion. For every moment order \(1\le p<\infty\),
\begin{equation}\label{mainmoment}
 \left(\E\left[
   \left(\max_{1\le i\le N}\sup_{0\le t\le T}
           |X_i(t)-\bar X_i(t)|\right)^p
 \right]\right)^{1/p}
       \le C_{p,T} N^{-r(\beta)} .
\end{equation}
The maximum and supremum are taken for each realization. The expectation averages the \(p\)-th power of this trajectory error over the joint law of the initial positions and Brownian motions.
The constant \(C_{p,T}\) in \eqref{mainmoment} depends only on the spatial dimension \(d\), the observation time \(T\), the chemotactic sensitivity \(\chi\) in \eqref{KS}, the regularity bound \(R_T\) in \eqref{reg}, the time-cutoff exponent \(\beta\) and the moment order \(p\).

For any trajectory-error exponent \(0<\alpha<r(\beta)\) and any failure-probability exponent \(\gamma>0\),
\begin{equation}\label{maintail}
 \Prb\left(\max_{1\le i\le N}\sup_{0\le t\le T}
              |X_i(t)-\bar X_i(t)|\ge N^{-\alpha}\right)
       \le C_{\alpha,\beta,\gamma,T}N^{-\gamma}.
\end{equation}
The constant \(C_{\alpha,\beta,\gamma,T}\) in \eqref{maintail} depends only on \(d,T,\chi,R_T,\beta\) as above and on the two exponents \(\alpha,\gamma\) in \eqref{maintail}.
Both estimates are uniform in the particle number \(N\ge2\), in the choice of drift \eqref{inc} or \eqref{exc}, and over all degradation rates \(\lambda\ge0\) and admissible initial data and solutions for which \eqref{reg} holds with the same \(R_T\).
\end{theorem}

\begin{corollary}[Propagation of chaos]\label{chaos}
For any fixed \(k\) distinct labels, the joint path law converges weakly on \(C([0,T];\R^d)^k\) to the \(k\)-fold product of the law of \(\bar X_1\). With the maximum of the component uniform distances, the bounded Lipschitz distance is at most \(C_{1,T}N^{-r(\beta)}\), where \(C_{1,T}\) is the constant in \eqref{mainmoment} at \(p=1\). At each common time \(t\) the limiting marginal is \(\rho_t^{\otimes k}\), with the same bound uniformly for \(0\le t\le T\).
\end{corollary}

The range in Theorem~\ref{main} is explicit. Within this estimate the two powers balance at \(\beta=1/(d+2)\). In the plane the time cutoff \(N^{-1/4}\) gives a maximum error of order \(N^{-1/8}\) in each fixed moment norm. In three dimensions the corresponding values are \(N^{-1/5}\) and \(N^{-1/10}\). The spatial diffusion length associated with a time lag \(\varepsilon\) is of order \(\sqrt\varepsilon\). All exponents denoted by \(\beta\) in the theorem refer to the \emph{time} lag.

\paragraph{The interval of regularity.}
The role of \eqref{reg} is to separate the lifetime of the continuum solution from the time scale of the particle approximation. Corrias and Perthame \cite{CP} identified critical spaces for the fully parabolic system and established global existence for small data. In the plane, Calvez and Corrias \cite{CC} obtained global solutions below the critical mass by free energy estimates. Blanchet et al.\ \cite{BMMP} constructed solutions by a variational time discretization, using the Wasserstein distance for the population and the \(L^2\) distance for the chemical. Carrapatoso and Mischler \cite{CM} proved uniqueness in the free energy class under their assumptions on the data. For related results on the Cauchy problem and its large-time asymptotics we refer to Corrias, Escobedo and Matos \cite{CEM}.

The dependence on the chemical time scale is significant. When the relative diffusion rate is allowed to vary, Biler, Corrias and Dolbeault \cite{Biler} constructed planar self-similar solutions whose mass exceeds \(8\pi\) in the usual unit-sensitivity normalization. At critical mass Hosono \cite{Hosono} established global existence in the plane without symmetry or moment assumptions. The particle estimate here uses the specific spatial bounds in \eqref{reg} on the chosen interval. In particular, its proof requires a bound on the spatial Lipschitz constant of the drift even when a global weak solution is available.

\paragraph{Particle approximations with memory.}
There is a dimensional obstruction to passing directly from the one-dimensional theory to \eqref{pair}. Jabir, Talay and Toma\v{s}evi\'c \cite{JTT} proved well-posedness and propagation of chaos without smoothing in one dimension. Their change of measure uses time integrability of the spatial \(L^2\) norm of the interaction. As observed in \cite[Section~1]{FT}, heat scaling gives
\[
 \|\nabla G_u\|_2=\|\nabla G_1\|_2\,u^{-(d+2)/4}.
\]
The integral over \(0<u<1\) is finite in dimension one and diverges already in dimension two. In the plane, Fournier and Toma\v{s}evi\'c \cite{FT} construct the uncut system without self-history for sufficiently small sensitivity. They establish tightness of the empirical path measures and identify their limit points through a nonlinear martingale problem. Theorem~\ref{main} estimates the distance of every coupled path to its reference path as a positive cutoff tends to zero with \(N\).

\paragraph{Relation to the logarithmic cutoff.}
Chen, Wang and Yang first compare a particle to the self-consistent process at the same positive cutoff. Their estimate \cite[Eq.~(1.9)]{CWY} for the expected uniform distance of a single paired trajectory has the form
\[
 \frac{C_T}{\sqrt N\,\varepsilon^{d/2}}
        \exp\big(C_T\varepsilon^{-(d+2)/2}\big).
\]
They then control the cutoff error of the macroscopic system, obtaining propagation of chaos at \(\varepsilon\) of order \((\log N)^{-2/(d+2)}\) under initial-data hypotheses ensuring a regular continuum solution. The exponential in this displayed upper bound exceeds every power of \(N\) when \(\varepsilon=N^{-\beta}\). We keep their fully connected microscopic equation and use a different estimate before applying trajectory stability. We take regularity on \([0,T]\) as a hypothesis and prove the particle approximation directly to the law at zero cutoff.

\paragraph{Instantaneous interactions and empirical densities.}
For an elliptic chemical equation, the field of each particle is evaluated at its current position as a source. In this setting Ha\v{s}kovec and Schmeiser \cite{HS} studied convergence to measure solutions, and Liu and Yang \cite{LY} analyzed a random particle blob method. Ca\~nizares Garc\'ia and Pickl \cite{CGP} obtained a quantitative trajectory approximation with a spatial cutoff \(N^{-a}\), \(0<a<1/2\), for subcritical planar sensitivity. The singularity can also be varied in the force law itself, as in the subcritical kernel studied by Godinho and Qui\~ninao \cite{GQ}.

For the planar Newtonian force, particles can collide even in a regime in which the limiting density stays regular. Fournier and Jourdain \cite{FJ} analyze these collisions through Bessel processes. Tardy \cite{Tardy} studies weak convergence of the empirical measure in the subcritical and critical cases. Bresch, Jabin and Wang \cite{BJW} obtain quantitative estimates for singular attraction by means of a modulated free energy. In \eqref{pair}, a lower bound on all pairwise distances at time \(t\) would still leave the earlier source positions \(X_j(r)\), \(r<t\), uncontrolled.

For spatially mollified instantaneous interactions, Olivera, Richard and Toma\v{s}evi\'c \cite{ORT} developed estimates for the mild equation of a smoothed empirical density and its stochastic convolution. The heat kernel in \eqref{pair} makes such a density especially useful for a historical signal. Write \(\mu_t^N=N^{-1}\sum_j\delta_{X_j(t)}\). Whenever \(t-r\ge\varepsilon\) we have the exact identity
\begin{equation}\label{idea}
 \nabla P_{t-r}(\mu_r^N-\rho_r)
   =\nabla P_{t-r-h}\big[P_h(\mu_r^N-\rho_r)\big],
       \qquad h=\varepsilon/2 .
\end{equation}
Here and below a density also denotes its associated measure. The outer convolution on the right has \(L^1\) norm at most \(C(t-r)^{-1/2}\), uniformly in the cutoff. The microscopic equations are unchanged by introducing \(h\) in the proof. The issue is to control the quantity inside the square brackets along the interacting system, where the particle positions are dependent.

\paragraph{Other representations of the signal.}
Stevens \cite{Stevens} models both the cells and the chemical by particles. In this description the cells create chemical particles, which diffuse and disappear. Fournier and Toma\v{s}evi\'c \cite{FTtwo} study two different limits of this construction in the plane. They approximate the doubly parabolic equation as the number of cells grows at small sensitivity. With a fixed number of cells, increasing the chemical production rate instead leads to a system in which the cells interact through their past trajectories. In \eqref{pair} the chemical has already been integrated out, and the parameter that tends to zero is the minimum age of a source.

Regularizing the production of the chemical in space leads to another class of models. Budhiraja and Fan \cite{BF} obtain uniform-in-time particle estimates with smooth deposition and a confining potential under appropriate stability conditions. Wieczorek \cite{Wiek} treats a population with births and deaths coupled to a chemical field. For more general path-dependent equations, Bernou and Liu \cite{Bernou} analyze time discretization and particle sampling of the past marginal laws. Le Meur \cite{LeMeur} gives quantitative coupling estimates for systems with regular memory interactions, including uniform-in-time estimates under a contraction condition. In \eqref{pair} the spatial Lipschitz bound of a single source diverges as the minimum age tends to zero. The estimate \eqref{idea} is the step that allows us to use a stability constant independent of that age.

A numerical alternative is to advance the chemical concentration together with the cells. Wang, Xin and Zhang \cite{Wang} use a spectral representation of the chemical in three dimensions. B.~Hu et al.\ \cite{SIPFr} analyze a random batch approximation of this particle--field method, and J.~Hu et al.\ \cite{PIC} use local particle--grid interpolation and a fast Fourier transform. These schemes compress the past into a field on a time grid. The parameter \(\varepsilon\) in Theorem~\ref{main} specifies a lag in a continuous-time equation, with the receiving position always evaluated at the present time.

Section~\ref{systems} constructs the cutoff systems and the synchronous continuum comparison. Section~\ref{empirical} derives the empirical mild equation and estimates its random terms. Section~\ref{stability} proves stability of the smoothed empirical density and the history field. Section~\ref{finish} transfers these estimates to all trajectories, proves propagation of chaos and records the balance of scales.

\section{Well-posedness and the regularized signal}\label{systems}

We give the estimates for fixed positive cutoff first. Their dependence on the cutoff is important: the Lipschitz bound that constructs the microscopic process will not be the stability constant in the mean-field limit. For a spatial field, \(\|\cdot\|_\infty\) denotes its \(L^\infty(\R^d)\) norm, using the Euclidean norm for vectors. For a scalar random variable \(Y\), we write \(\|Y\|_{L^p(\Prb)}=(\E[|Y|^p])^{1/p}\) for \(1\le p<\infty\).

\subsection{Heat kernel estimates}

\begin{lemma}\label{heat}
For \(u>0\) the heat kernel satisfies
\begin{align}
 \|G_u\|_1&=1,& \|\nabla G_u\|_1&=\|\nabla G_1\|_1 u^{-1/2},\label{grad1}\\
 \|\nabla G_u\|_\infty&\le C_du^{-(d+1)/2},&
 \|\nabla^2G_u\|_\infty&\le C_du^{-(d+2)/2}.\label{gradinf}
\end{align}
For \(h>0\) and a positive finite measure \(\nu\),
\begin{equation}\label{weightedheat}
 \int |x-y|G_h(x-y)\,\nu(dy)
         \le C_d\sqrt h\,P_{2h}\nu(x).
\end{equation}
In addition, if \(u\ge2h\), a finite signed measure \(\eta\) satisfies
\begin{equation}\label{gradmeasure}
 \|\nabla P_u\eta\|_\infty
        \le C_d u^{-1/2}\|P_h\eta\|_\infty .
\end{equation}
\end{lemma}
\begin{proof}
Write \(G_u(z)=u^{-d/2}G_1(z/\sqrt u)\). Each spatial derivative contributes \(u^{-1/2}\). The Gaussian and its derivatives at unit time are bounded, and the first derivative is integrable. This proves \eqref{grad1}--\eqref{gradinf}. To obtain \eqref{weightedheat}, put \(a=|x-y|/\sqrt h\). The ratio of \(|x-y|G_h(x-y)\) to \(\sqrt h G_{2h}(x-y)\) is \(2^{d/2}a e^{-a^2/8}\), bounded for \(a\ge0\). Integrate the pointwise inequality against \(\nu\). Finally \(P_u=P_{u-h}P_h\) and \(u-h\ge u/2\). Young's convolution inequality with \(\nabla G_{u-h}\) proves \eqref{gradmeasure}.
\end{proof}

There are two different operations on short time intervals in the proof. Integrating a density against \(\nabla G_u\) uses \(\|\nabla G_u\|_1\) and costs only \(O(\sqrt\varepsilon)\) for \(0<u<\varepsilon\). Integrating a single point mass against the same kernel can cost \(\|\nabla G_u\|_\infty\), whose integral down to zero diverges. We will apply the former estimate to the missing continuum history and the latter only at lags bounded away from zero.

\subsection{Construction at a fixed cutoff}

For a continuous source trajectory \(z:[0,T]\to\R^d\) denote its field by
\[
 H^\varepsilon[z](t,x)
 =\chi\int_0^{(t-\varepsilon)_+}
           e^{-\lambda(t-r)}\nabla G_{t-r}(x-z(r))\,dr .
\]
Let \(K_{\varepsilon,T}=\chi\int_\varepsilon^{T\vee\varepsilon}
\|\nabla^2G_u\|_\infty\,du\). The mean value theorem gives, for any two continuous sources \(z,z'\) and observation points \(x,x'\),
\begin{align}
 &|H^\varepsilon[z](t,x)-H^\varepsilon[z'](t,x')|\nonumber\\
 &\hspace{10mm}\le K_{\varepsilon,T}
       \big(|x-x'|+\sup_{0\le r\le t}|z(r)-z'(r)|\big).
 \label{historylip}
\end{align}
By \eqref{gradinf}, \(K_{\varepsilon,T}\le C\varepsilon^{-d/2}\). Independently of the source and \(t\), we have the size bound
\begin{equation}\label{Asize}
 \|H^\varepsilon[z](t)\|_\infty
 \le C\int_\varepsilon^{T\vee\varepsilon}u^{-(d+1)/2}\,du
 \le C_d\chi\,\varepsilon^{-(d-1)/2}.
\end{equation}
We use \(d\ge2\) in the last power estimate. By \eqref{b}, \(b_{\mathrm{init}}(s)=e^{-\lambda s}P_s b(0)\), where \(b(0)=\chi\nabla c_0\). Averaging the spatial increments of \(b(0)\) against the heat kernel gives
\[
 |b_{\mathrm{init}}(s,x)-b_{\mathrm{init}}(s,y)|\le e^{-\lambda s}L_b(0)|x-y|
 \qquad(0\le s\le T,\ x,y\in\R^d),
\]
with \(L_b(0)\) defined in \eqref{reg}.

\begin{proposition}[Cutoff dynamics]\label{well}
For each \(N\ge2\) and \(\varepsilon>0\), either choice \eqref{inc} or \eqref{exc} yields a pathwise unique continuous strong solution of \eqref{SDE} on \([0,T]\). Its joint law is exchangeable.
\end{proposition}
\begin{proof}
Fix the initial positions and Brownian paths on their event of continuity. Starting with \(X_i^{(0)}(t)=\xi_i+\sqrt2 B_i(t)\), define \(X^{(n+1)}\) by using \(X^{(n)}\) at all places in the drift in the integral equation. For either normalization the weights in each row are nonnegative and sum to one. If \(e_n(t)\) is the maximum over labels and times up to \(t\) of the difference of iterates \(n+1\) and \(n\), \eqref{historylip} gives
\[
 e_{n+1}(t)\le L_{\varepsilon,T}\int_0^t e_n(s)\,ds,
 \quad
 L_{\varepsilon,T}=L_b(0)+2K_{\varepsilon,T}.
\]
The bound \eqref{Asize} gives \(e_0(T)<\infty\). Iteration yields
\(e_n(T)\le e_0(T)(TL_{\varepsilon,T})^n/n!\). The iterates converge uniformly to the solution of \eqref{SDE}. Each iterate is adapted because the field depends only on source positions prior to the time of evaluation. Adaptedness passes to the limit. The same integral inequality and Gr\"onwall's lemma applied to two solutions prove pathwise uniqueness. Simultaneous relabeling of all drivers and initial data relabels the system by uniqueness, which gives exchangeability. The uniform drift bound rules out explosion on finite intervals.
\end{proof}

One can also construct the system interval by interval: on \([k\varepsilon,(k+1)\varepsilon]\) the entire required source history is known by time \(k\varepsilon\). The receiving position continues to evolve. The cutoff is a delay in the source variable only. Freezing the receiving position at the start of every interval would approximate a different equation.

\subsection{The common field and the diagonal correction}

It will be convenient to associate a single empirical field with either system. For the empirical measure \(\mu_t^N\) of the chosen trajectories, define
\begin{align}
 b_{\mathrm{emp}}^{N,\varepsilon}(t)&=b_{\mathrm{init}}(t)+\chi\int_0^{(t-\varepsilon)_+}e^{-\lambda(t-r)}
                           \nabla P_{t-r}\mu_r^N\,dr . \label{common}
\end{align}
For \eqref{inc} we have \(b_i^N=b_{\mathrm{emp}}^{N,\varepsilon}\). For \eqref{exc}, elementary algebra gives, for the same configuration of histories,
\begin{equation}\label{diagid}
 b_i^N-b_{\mathrm{emp}}^{N,\varepsilon}
     =\frac{1}{N-1}\left(\frac1N\sum_{j=1}^N H_j^\varepsilon
                                      -H_i^\varepsilon\right).
\end{equation}
Here \(b_{\mathrm{init}}\) cancels since it is present with coefficient one in both fields. Write
\[
 \delta_{N,\varepsilon}=
 \begin{cases}
 0,&\text{for \eqref{inc}},\\
 C_d\chi\,N^{-1}\varepsilon^{-(d-1)/2},&\text{for \eqref{exc}} .
 \end{cases}
\]
Increasing \(C_d\) in the second line, \eqref{Asize} and \(1/(N-1)\le2/N\) prove
\begin{equation}\label{diagunif}
 \sup_{t\le T}\max_i\|b_i^N(t)-b_{\mathrm{emp}}^{N,\varepsilon}(t)\|_\infty
       \le\delta_{N,\varepsilon}.
\end{equation}
This is an estimate on the fields evaluated on a single realization. We will use it in the empirical equation of the system that produced that realization. It does not by itself estimate the distance between solutions of the two systems.

\subsection{Identification of the comparison process}

The bounded Lipschitz drift in \eqref{ref} gives a unique strong solution for each independent pair \((\xi_i,B_i)\) by the same iterative argument without source histories. To check its law, let \(\nu_t\) be the time marginal for one label. Testing the stochastic equation against a backward heat solution yields the linear mild equation
\[
 \nu_t=P_t\rho_0-\int_0^t\nabla\!\cdot P_{t-s}(b(s)\nu_s)\,ds .
\]
This identity holds against smooth test functions, hence also as a measure identity: the total variation of the integrand is bounded by \(C(t-s)^{-1/2}\|b(s)\|_\infty\). The right hand side is an \(L^1\) function for \(t>0\). Equation~\eqref{mildrho} is the same linear equation with the prescribed field \(b\). Subtracting the two identities and using \eqref{grad1} gives
\[
 \|\nu_t-\rho_t\|_{\rm TV}
 \le C\int_0^t(t-s)^{-1/2}\|\nu_s-\rho_s\|_{\rm TV}\,ds ,
\]
where the norm is the total mass of the variation measure. Iterating once replaces the kernel by the constant \(\int_s^t(t-r)^{-1/2}(r-s)^{-1/2}dr=\pi\); ordinary Gr\"onwall then gives \(\nu_t=\rho_t\). In particular \eqref{ref} produces independent copies with the required one-time laws. Only uniqueness for the linear equation with this drift is used in this argument.

\section{Evolution of the smoothed empirical density}\label{empirical}

The use of a density reconstructed from a growing number of particles in a shrinking region goes back to the theory of moderate interactions. Oelschl\"ager \cite{Oel} proved a law of large numbers for such diffusions, and Jourdain and M\'el\'eard \cite{JM} studied propagation of chaos and fluctuations for smooth initial data. In the setting of singular kernels, the estimates of Olivera, Richard and Toma\v{s}evi\'c \cite{ORT,ORTks} control the evolution of the smoothed empirical measure. In the present problem we may choose the smoothing time after the trajectories have been constructed. For now \(h\) denotes any number in \((0,1]\). Put
\begin{equation}\label{qdef}
 q_t=P_h\mu_t^N,\qquad v_t=P_h\rho_t,\qquad
 D_t=\|q_t-v_t\|_\infty .
\end{equation}
The comparison field later uses \(h=\varepsilon/2\). The probabilistic estimates in this section only require that the Brownian noises in \eqref{SDE} be independent and that the drifts be adapted and bounded for each fixed cutoff. No assumption of independence is made on the cloud at a positive time.

\subsection{The mild identity}

Define the vector measure of empirical flux by
\begin{equation}\label{flux}
 J_s^N=\frac1N\sum_{j=1}^N b_j^N(s,X_j(s))\,\delta_{X_j(s)}.
\end{equation}
In the model without self-history the entries \(b_j^N\) differ from one another. Writing \(J^N\) first avoids treating them as one function of \(x\) on the support of the empirical measure. For either normalization the smoothed empirical equation is
\begin{equation}\label{mildemp}
 q_t=P_tq_0-\int_0^t\nabla\!\cdot P_{t-s}P_h J_s^N\,ds+Z_t^h ,
\end{equation}
with the following scalar stochastic convolution:
\begin{equation}\label{Zdef}
 Z_t^h(x)=-\frac{\sqrt2}{N}
        \sum_{j=1}^N\int_0^t\nabla G_{h+t-s}(x-X_j(s))\cdot dB_j(s).
\end{equation}
To verify \eqref{mildemp} for fixed \(t,x\), apply It\^o's formula to
\(G_{h+t-s}(x-X_j(s))\) for \(0\le s\le t\). The time derivative of the kernel is \(-\Delta G_{h+t-s}\) and its second spatial derivative contributes \(+\Delta G_{h+t-s}\) by the factor \(\sqrt2\) in \eqref{SDE}. The derivative in the position variable is the negative of the derivative in \(x\). This gives both minus signs in \eqref{mildemp}--\eqref{Zdef}. Integrate, sum over labels and use the heat semigroup property. All derivatives appearing at this stage are bounded for fixed \(h>0\).

Apply \(P_h\) to \eqref{mildrho} and subtract from \eqref{mildemp}. With the time dependence of \(b\) indicated by \(b_s=b(s,\cdot)\), we obtain
\begin{align}
 q_t-v_t
 &=P_t(q_0-v_0)+Z_t^h\nonumber\\
 &\quad-\int_0^t\nabla\!\cdot P_{t-s}
                \big[P_h(J_s^N-\rho_s b_s)\big]\,ds .\label{comparison}
\end{align}
The initial and martingale terms in this equation can be controlled on the whole interval before estimating the flux. We denote their combined size by
\begin{equation}\label{R}
 R_{N,h}=\|q_0-v_0\|_\infty+\sup_{0\le t\le T}\|Z_t^h\|_\infty .
\end{equation}
The next two lemmas give a bound for every finite moment of \(R_{N,h}\). This order of estimates will allow an algebraically small failure probability of any prescribed order in the final localization.

\subsection{Fluctuation of the empirical initial data}

Use the Fourier transform convention
\[
 \widehat f(\zeta)=\int e^{-\mathrm{i}\zeta\cdot x} f(x)\,dx,\qquad
 f(x)=(2\pi)^{-d}\int e^{\mathrm{i}\zeta\cdot x}\widehat f(\zeta)\,d\zeta .
\]
Here \(\zeta\in\R^d\) is the Fourier frequency and \(\mathrm{i}^2=-1\). The heat multiplier is \(e^{-h|\zeta|^2}\).

\begin{lemma}\label{initial}
For each \(p\ge2\), the i.i.d.\ initial sample satisfies
\[
 \big\|\,\|P_h(\mu_0^N-\rho_0)\|_\infty\,\big\|_{L^p(\Prb)}
                   \le C_{d,p}N^{-1/2}h^{-d/2}.
\]
\end{lemma}
\begin{proof}
At a frequency \(\zeta\), the Fourier transform of the centered empirical measure is
\[
 \frac1N\sum_{j=1}^N
       \big(e^{-\mathrm{i}\zeta\cdot\xi_j}-\E e^{-\mathrm{i}\zeta\cdot\xi_j}\big).
\]
Its summands are independent, centered and bounded by two in modulus before dividing by \(N\). For completeness, expose the initial positions in increasing order and take partial sums of the centered variables. The real and imaginary parts are martingales whose sums of squared increments are each bounded by \(4N\). The discrete Burkholder--Davis--Gundy inequality \cite{BDG} gives an \(L^p\) bound \(C_p\sqrt N\) for each unnormalized sum. Hence the centered empirical Fourier coefficient has \(L^p\) norm at most \(C_p N^{-1/2}\), uniformly in \(\zeta\). This calculation does not require finite position moments.

For each realization, multiplication by the integrable Gaussian Fourier multiplier permits inversion. Taking the spatial supremum bounds the answer by the integral of the absolute Fourier coefficients. Minkowski's integral inequality therefore gives
\[
 \big\|\,\|q_0-v_0\|_\infty\,\big\|_{L^p(\Prb)}
 \le C_p N^{-1/2}\int_{\R^d}e^{-h|\zeta|^2}\,d\zeta .
\]
The substitution \(\eta=\sqrt h\,\zeta\) proves the stated estimate.
\end{proof}

\subsection{The Brownian convolution on the full observation interval}

\begin{lemma}\label{noise}
The process in \eqref{Zdef} has a version continuous in \(t\) with values in bounded continuous functions of \(x\), and for each \(p\ge2\)
\begin{equation}\label{noiseest}
 \left\|\sup_{0\le t\le T}\|Z_t^h\|_\infty\right\|_{L^p(\Prb)}
       \le C_{d,p}\sqrt T\,N^{-1/2}h^{-(d+1)/2}.
\end{equation}
\end{lemma}
\begin{proof}
Fix \(\zeta\) and define the complex martingale
\begin{equation}\label{M}
 M_t(\zeta)=\frac1N\sum_{j=1}^N
           \int_0^t e^{-\mathrm{i}\zeta\cdot X_j(s)}\,\zeta\cdot dB_j(s).
\end{equation}
Orthogonality of the Brownian drivers makes all cross brackets for different \(j\) vanish. The sum of the brackets of its real and imaginary parts equals \(t|\zeta|^2/N\), since the squares of the real and imaginary parts of the phase sum to one. The Burkholder--Davis--Gundy inequality \cite{BDG} for continuous martingales gives
\begin{equation}\label{maxfreq}
 \left\|\sup_{t\le T}|M_t(\zeta)|\right\|_{L^p(\Prb)}
                \le C_p\sqrt{T/N}\,|\zeta|.
\end{equation}
Correlations of the \(X_j(s)\) do not alter this bracket computation. The phases need only be predictable, which follows from adaptedness and continuity.

Up to the constant \(-\mathrm{i}\sqrt2\), the Fourier coefficient of \eqref{Zdef} at time \(t\) is
\[
 e^{-h|\zeta|^2} \int_0^t e^{-(t-s)|\zeta|^2}\,dM_s(\zeta).
\]
Writing \(a=|\zeta|^2\) and integrating the deterministic \(s\)-factor by parts gives
\[
 \int_0^t e^{-(t-s)a}\,dM_s
   = M_t-a\int_0^t e^{-(t-s)a}M_s\,ds .
\]
The integral of \(a e^{-(t-s)a}\) is at most one. Taking the supremum in \(t\) thus costs at most twice the maximal function in \eqref{maxfreq}. This step retains one common event for the whole interval, without estimating the time increments of each particle separately.

We detail the inversion. Invert first on \(|\zeta|\le L\), by deterministic integration of the frequency martingales against \(e^{\mathrm{i}\zeta\cdot x-h|\zeta|^2}\). For each fixed \(t,x\) the interchange with stochastic integration follows by square-integrable approximation of the frequency integral. An upper bound for the integral of the square-integrand norms is a constant times \(\sqrt{T/N}\int e^{-h|\zeta|^2}|\zeta|\,d\zeta<\infty\); one may equally apply the stochastic Fubini theorem \cite{Veraar} to each of the finitely many Brownian integrals. The required jointly measurable versions of the frequency integrands are obtained by approximating the adapted phases by left-endpoint step functions, first on bounded frequency balls. Dominated convergence and the It\^o isometry give convergence of these approximations in the product of frequency measure and probability there. This yields the frequency integrals and the continuous martingale versions for almost every frequency.

The contribution from a frequency set \(A\) to the \(L^p\) norm of the supremum over \(t,x\) is at most
\[
 C_p\sqrt{T/N}\int_A e^{-h|\zeta|^2}|\zeta|\,d\zeta .
\]
Indeed, bound the absolute value of each inverted coefficient by its time supremum, then use Minkowski and \eqref{maxfreq}. For the tails \(|\zeta|>L\), the displayed expression tends to zero. On each ball the time-continuous coefficients have integrable time suprema almost surely, by the same estimate with \(p=2\). Dominated convergence in frequency gives continuity in \(t\) uniformly in \(x\), and continuity in \(x\) for each \(t\). The full integral has the same properties. At fixed \(t,x\) it agrees with \eqref{Zdef} by the preceding interchange, or by the isometry and inversion of the heat kernel gradient. Finally
\[
 \int_{\R^d} |\zeta|e^{-h|\zeta|^2}\,d\zeta
      =h^{-(d+1)/2}\int_{\R^d}|\eta|e^{-|\eta|^2}\,d\eta,
\]
which proves \eqref{noiseest}.
\end{proof}

For the continuous version just constructed, \eqref{mildemp} and \eqref{comparison} hold on a single event of probability one for all \(t,x\). One may first impose the identities on countable dense subsets. The left side \(q_t\) is a finite sum of translates of \(G_h\) by continuous paths. The drift integrals at fixed \(h\) have kernels \(\nabla G_{h+t-s}\) bounded with bounded spatial and time derivatives on the relevant range of lags. The drift is bounded for fixed \(\varepsilon\), and dominated convergence supplies continuity of these terms. The same reasoning in the deterministic smoothed equation gives continuity in the supremum norm for \(v_t\). In particular \(D_t\) is continuous and measurable; its spatial supremum can be taken over a countable dense set.

Combining Lemmas~\ref{initial} and \ref{noise} gives, for \(h\le1\),
\begin{equation}\label{Rest}
 \|R_{N,h}\|_{L^p(\Prb)}\le C_{d,p,T}N^{-1/2} h^{-(d+1)/2}.
\end{equation}
The bound loses a power of frequency because the empirical noise is a spatial divergence. We have estimated that divergence before exploiting any high-frequency damping over the observation interval. This yields a simple sufficient range of time cutoffs. The ensuing cutoff restriction is a consequence of this bound and does not establish a necessary range for convergence.

\section{Stability of the empirical history field}\label{stability}

For the convergence estimates we take \(0<\varepsilon\le1\) and \(h=\varepsilon/2\). Our first estimate compares the empirical drift to \eqref{b} throughout space. We then compare their fluxes after smoothing and obtain an integral inequality for \(D_t\). All constants used to close that inequality are independent of the cutoff.

\subsection{Past sources and the missing recent signal}

\begin{lemma}[Field estimate]\label{field}
For either particle system, pathwise,
\begin{equation}\label{fieldest}
 \|b_{\mathrm{emp}}^{N,\varepsilon}(t)-b(t)\|_\infty
 \le C\sqrt{\varepsilon}+
              C\int_0^t (t-r)^{-1/2}D_r\,dr ,
                 \qquad 0\le t\le T .
\end{equation}
The same statement for \(b_i^N\) has an additional \(\delta_{N,\varepsilon}\) on the right, simultaneously for all \(i\).
\end{lemma}
\begin{proof}
Put \(a_t=(t-\varepsilon)_+\). The initial concentration term agrees in both fields and cancels. Subtracting \eqref{b} from \eqref{common} gives two integrals,
\begin{align}
 b_{\mathrm{emp}}^{N,\varepsilon}(t)-b(t)
 &=\chi\int_0^{a_t} e^{-\lambda(t-r)}
       \nabla P_{t-r}(\mu_r^N-\rho_r)\,dr \nonumber\\
 &\quad-\chi\int_{a_t}^t e^{-\lambda(t-r)}
                         \nabla P_{t-r}\rho_r\,dr . \label{fieldparts}
\end{align}
In the first integral the lag \(u=t-r\) is at least \(\varepsilon\), except for the empty interval when \(t\le\varepsilon\). By \eqref{idea} and \eqref{gradmeasure} its integrand is bounded by \(C(t-r)^{-1/2}D_r\). In the second integral use \(\|\nabla P_u\rho_r\|_\infty\le C u^{-1/2}\|\rho_r\|_\infty\). Its time integral is at most \(2C\sqrt{\min\{t,\varepsilon\}}\), uniformly from the initial time onwards. Enlarging the first time interval in the nonnegative upper bound proves \eqref{fieldest}. The claim for the leave-one-out normalization follows from \eqref{diagunif}.
\end{proof}

All particle dependence in the first integral of \eqref{fieldparts} is measured at the source time \(r\). Differentiating the original force with respect to the receiving position before making this comparison would apply \(\nabla^2G_{t-r}\) to individual atoms. Equation~\eqref{idea} replaces that operation by the first derivative of a kernel acting on a function whose error is measured in \(L^\infty\). For \(h=\varepsilon/2\) the resulting time weight is integrable uniformly down to the moving endpoint \(r=t-\varepsilon\). This is why the construction constant in \eqref{historylip} can be kept out of the stability estimate.

\subsection{Comparison of the two fluxes}

The flux at a particle position contains the product of a possibly large empirical density after smoothing with an error in the field. Define
\begin{equation}\label{stop}
 S=T\wedge\inf\{t\in[0,T]:D_t\ge1\},\qquad \inf\varnothing=+\infty .
\end{equation}
Initially \(D_0\) is random and need not be smaller than one. In all stopped inequalities below we work on paths with \(D_0<1\). On such paths \(D_s\le1\) for \(0\le s\le S\). The good event used at the end of this section will imply \(D_0<1\). On the stopped interval we have
\begin{equation}\label{qbound}
 \|q_s\|_\infty\le 1+\|\rho_s\|_\infty,\qquad
 \|P_{2h}\mu_s^N\|_\infty=\|P_hq_s\|_\infty\le \|q_s\|_\infty .
\end{equation}
Although the threshold is fixed, the estimate on this interval will be of order tending to zero.

\begin{lemma}[Commutation with the continuum drift]\label{comm}
Let \(\nu\) be a positive finite measure and \(w:\R^d\to\R^d\) a bounded function. Suppose that a constant \(L_w\ge0\) satisfies \(|w(x)-w(y)|\le L_w|x-y|\) for all \(x,y\in\R^d\). Then
\begin{equation}\label{commest}
 |P_h(w\nu)(x)-w(x)P_h\nu(x)|
 \le C L_w\sqrt h\,P_{2h}\nu(x).
\end{equation}
Consequently on \(s\le S\), \(D_0<1\),
\[
 \|P_h[b_s(\mu_s^N-\rho_s)]\|_\infty\le C(D_s+\sqrt h).
\]
\end{lemma}
\begin{proof}
The left side of \eqref{commest} is bounded by the integral of
\(G_h(x-y)|w(y)-w(x)|\) against \(\nu\). Bound the increment by \(L_w|y-x|\) and apply \eqref{weightedheat}. Take \(w=b_s\) and \(L_w=L_b(s)\) from \eqref{reg}. Use the estimate first with \(\nu=\mu_s^N\), then with \(\nu=\rho_s(y)\,dy\) and subtract. The term in which the drift is evaluated at \(x\) is \(b_s(x)(q_s(x)-v_s(x))\), of norm at most \(\|b_s\|_\infty D_s\). For the two remainders use \(L_b(s)\le R_T\), \eqref{qbound} and \(\|P_{2h}\rho_s\|_\infty\le\|\rho_s\|_\infty\).
\end{proof}

\begin{proposition}[Stopped flux error]\label{fluxprop}
On the same interval one has
\begin{align}
 \|P_h(J_s^N-\rho_s b_s)\|_\infty
 &\le C\left(D_s+\sqrt\varepsilon+\delta_{N,\varepsilon}
                    +\int_0^s (s-r)^{-1/2}D_r\,dr\right). \label{fluxest}
\end{align}
\end{proposition}
\begin{proof}
Insert \(\mu_s^Nb_s\) between the two measures. Lemma~\ref{comm} treats the difference between \(\mu_s^Nb_s\) and \(\rho_s b_s\). The remaining term at \(x\) is exactly
\[
 \frac1N\sum_{j=1}^N G_h(x-X_j(s))
             \big[b_j^N(s,X_j(s))-b_s(X_j(s))\big].
\]
The heat kernel is positive, and the sum of its weights divided by \(N\) is \(q_s(x)\). Hence its absolute value is at most
\[
 q_s(x)\big(\|b_{\mathrm{emp}}^{N,\varepsilon}(s)-b_s\|_\infty
                         +\delta_{N,\varepsilon}\big).
\]
Use \eqref{qbound} and \eqref{fieldest}. Finally \(\sqrt h\le\sqrt\varepsilon\). In the inclusive system the correction is zero. In the exclusive system this estimate uses no cancellation between the removed diagonal and the other terms, so its uniformity over the receiving label follows already from \eqref{Asize}.
\end{proof}

We emphasize the order of the decomposition. The empirical drift is subtracted from the exact drift at the \emph{same particle position}. Only the exact drift is then compared at two different spatial points in the smoothed flux. Estimating a commutator with \(b_j^N\) in \eqref{commest} would generally produce a coefficient growing with \(N\) through \(\varepsilon\). The present decomposition uses regularity of the limit solution precisely in this step.

\subsection{A Volterra inequality with a cutoff-independent constant}

\begin{proposition}[Density stability]\label{densitystab}
There are positive constants \(\theta_T,C_T\) independent of \(N,\varepsilon\), with the following property. Put
\begin{equation}\label{defa}
 A_N=R_{N,h}+\sqrt\varepsilon+\delta_{N,\varepsilon}.
\end{equation}
On the event \(A_N\le \theta_T\),
\begin{align}
 \sup_{t\le T}D_t&\le C_T A_N,\label{Dstab}\\
 \max_i\sup_{t\le T}\|b_i^N(t)-b_t\|_\infty&\le C_T A_N.\label{bstab}
\end{align}
\end{proposition}
\begin{proof}
For the moment assume \(D_0<1\) and fix \(t\le S\). In \eqref{comparison}, \(\|P_t(q_0-v_0)\|_\infty\le\|q_0-v_0\|_\infty\). Taking the supremum of the time-\(t\) stochastic term also costs at most the quantity included in \(R_{N,h}\). Use \(\|\nabla G_{t-s}\|_1\le C(t-s)^{-1/2}\) in the flux integral, and insert Proposition~\ref{fluxprop}. This gives
\begin{align}
 D_t&\le R_{N,h}+C\sqrt{T}\big(\sqrt\varepsilon+\delta_{N,\varepsilon}\big)
       + C\int_0^t(t-s)^{-1/2}D_s\,ds \nonumber\\
 &\quad+C\int_0^t(t-s)^{-1/2}
                \int_0^s(s-r)^{-1/2}D_r\,dr\,ds .\label{double}
\end{align}
Both integrations use ordinary Lebesgue time measure. For the last term the integrand is nonnegative, so reversing the order is justified. For fixed \(r<t\),
\begin{equation}\label{beta}
 \int_r^t(t-s)^{-1/2}(s-r)^{-1/2}\,ds
 =\int_0^1(1-y)^{-1/2}y^{-1/2}\,dy=\pi .
\end{equation}
Thus the double convolution contributes \(C\pi\int_0^t D_r\,dr\). There is no factor depending on the smallest time lag.

For an explicit closure, on \((0,T]\) use \(1\le\sqrt T\,u^{-1/2}\) to combine the two integrals. With one deterministic constant \(C_T\) chosen to bound both coefficients, we obtain
\[
 D_t\le C_T A_N+C_T\int_0^t(t-s)^{-1/2}D_s\,ds,\qquad t\le S .
\]
Substitute this inequality a second time and use \eqref{beta} once more:
\[
 D_t\le C_T A_N(1+2C_T\sqrt T)+\pi C_T^2\int_0^t D_r\,dr .
\]
Ordinary Gr\"onwall bounds \(D_t\le C'_T A_N\) throughout \([0,S]\), with \(C'_T\) deterministic. Choose \(\theta_T<\min\{1/2,1/(2C'_T)\}\). On \(A_N\le \theta_T\) we have \(D_0\le R_{N,h}<1\), as needed above. If a crossing occurs at or before \(T\), continuity gives \(D_S=1\), contradicting \(D_S\le1/2\). The estimate extends to \([0,T]\), proving \eqref{Dstab}. Equation~\eqref{bstab} follows from Lemma~\ref{field}, the integral \(2\sqrt T\) of the time kernel and \eqref{diagunif}.
\end{proof}

The constants in this proposition are allowed to depend on the observation interval and the continuum bounds. Its localization concerns an entire density profile measured in the supremum norm. No uniform-in-time concentration theorem for the interacting positions has been presumed. Their dependence is already present in \eqref{comparison}, while the stochastic input was estimated using the independent driving noises in \eqref{M}.

\section{Trajectory convergence and propagation of chaos}\label{finish}

We first convert the pathwise field stability to a bound valid with high probability. We then prove the moment statement including the endpoint power \(r(\beta)\). Keeping these two steps separate makes it possible to see which loss requires a strict inequality in the probability threshold.

\subsection{Comparison along the common noise}

For the particle system with the chosen normalization put
\[
 E_N(t)=\max_{1\le i\le N}\sup_{0\le s\le t}|X_i(s)-\bar X_i(s)|.
\]
Subtracting \eqref{ref} from \eqref{SDE} cancels both the initial condition and the Brownian path for each label. At the same time \(s\) write
\begin{align*}
 b_i^N(s,X_i(s))-b_s(\bar X_i(s))
  &=b_i^N(s,X_i(s))-b_s(X_i(s))\\
  &\quad+b_s(X_i(s))-b_s(\bar X_i(s)).
\end{align*}
The first difference has norm at most \(\|b_i^N(s)-b_s\|_\infty\). By \eqref{reg}, the second has norm at most \(L_b(s)|X_i(s)-\bar X_i(s)|\le R_T E_N(s)\). Integrating, taking the time supremum and maximizing over \(i\) gives
\begin{equation}\label{trajectoryineq}
 E_N(t)\le\int_0^t\max_i\|b_i^N(s)-b_s\|_\infty\,ds
                 +R_T\int_0^t E_N(s)\,ds .
\end{equation}
By Proposition~\ref{densitystab} and Gr\"onwall,
\begin{equation}\label{pathgood}
 E_N(T)\le C_T A_N\quad\text{on }\{A_N\le \theta_T\}.
\end{equation}
This holds simultaneously for all trajectories because the first term of \eqref{trajectoryineq} was controlled as a field throughout space. No union bound over the labels occurs.

We also need a bound on \(E_N(T)\) for the exceptional paths. From \eqref{SDE} and \eqref{ref}, without field stability and without any moment assumption on \(\xi_i\),
\begin{equation}\label{pathbad}
 E_N(T)\le T\left(\sup_{t,i}\|b_i^N(t)\|_\infty+
                           \sup_t\|b_t\|_\infty\right)
          \le C_T(1+\varepsilon^{-(d-1)/2}).
\end{equation}
Here \eqref{Asize} bounds each source, and the total averaging weight is one. Since \(b(0)=\chi\nabla c_0\), the initial field satisfies
\(\|b_{\mathrm{init}}(t)\|_\infty=\|e^{-\lambda t}P_t b(0)\|_\infty\le R_T\).
All history weights are at most one for \(\lambda\ge0\). Thus the constant in \eqref{pathbad} can be chosen using only \(d,T,\chi,R_T\), as in \eqref{pathgood}. Cancellation of the Brownian motions and the shared initial positions also avoids any initial moment bound.

\subsection{Choice of the cutoff}

Introduce the positive exponent
\[
 \kappa=\frac{1-(d+1)\beta}{2}.
\]
For \(h=N^{-\beta}/2\), the estimate \eqref{Rest} becomes
\begin{equation}\label{kappanoise}
 \|R_{N,h}\|_{L^p(\Prb)}\le C_{p,T}N^{-\kappa},\qquad 2\le p<\infty .
\end{equation}
The deterministic part of \(A_N\) is at most
\[
 N^{-\beta/2}+C N^{-1+(d-1)\beta/2}.
\]
The second term occurs only without self-history. The difference between its decay exponent and that of the noise is
\[
 1-\tfrac{d-1}{2}\beta-\kappa=\tfrac12+\beta>0 .
\]
Thus both systems have
\begin{equation}\label{ANbound}
 \|A_N\|_{L^p(\Prb)}\le C_{p,T}\big(N^{-\beta/2}+N^{-\kappa}\big)
                 \le C'_{p,T}N^{-r(\beta)} .
\end{equation}
The condition \(\beta<1/(d+1)\) ensures \(\kappa>0\). For any fixed \(H>0\), Markov's inequality at the \emph{constant} threshold of Proposition~\ref{densitystab} yields
\begin{equation}\label{badprob}
 \Prb(A_N>\theta_T)\le C_{H,T}N^{-H}.
\end{equation}
Indeed, take the moment order \(q\ge2\) in \eqref{ANbound} so large that \(q r(\beta)\ge H\). There is no requirement that the constants in \eqref{kappanoise} be uniform in \(q\), as this choice is made before \(N\) tends to infinity.

\begin{proof}[Proof of Theorem~\ref{main}]
Fix \(p\ge2\). On the good event, \eqref{pathgood} and \eqref{ANbound} give
\[
 \E\big[E_N(T)^p\mathbf1_{\{A_N\le \theta_T\}}\big]
          \le C_{p,T}N^{-p r(\beta)}.
\]
On the complement, \eqref{pathbad} and \eqref{badprob} give
\[
 \E\big[E_N(T)^p\mathbf1_{\{A_N>\theta_T\}}\big]
      \le C_{p,H,T} N^{p\beta(d-1)/2-H}.
\]
Take \(H\ge p\beta(d-1)/2+p r(\beta)\) and then take the \(p\)-th root. This gives \eqref{mainmoment}. Orders below two follow from monotonicity of the moment norms on a probability space. For the probability assertion, apply Markov's inequality to \eqref{mainmoment}, choosing a moment \(p\ge2\) with \(p(r(\beta)-\alpha)\ge\gamma\). The strict gap between the accuracy in \eqref{maintail} and the endpoint in \eqref{mainmoment} pays for the chosen failure exponent.
\end{proof}

The scales can also be chosen for a requested accuracy. Given \(\alpha>0\), the proof allows an arbitrarily high algebraic probability at threshold \(N^{-\alpha}\) whenever
\[
             2\alpha<\beta<\frac{1-2\alpha}{d+1}.
\]
For this interval to be nonempty one needs \(\alpha<1/(2(d+2))\). Increasing the exponent \(\beta\) shrinks the length of the deleted history and improves the deterministic bias bound in \eqref{fieldparts}. It simultaneously resolves a narrower profile in the empirical comparison, increasing the cost in \eqref{noiseest}. At \(\beta=1/(d+2)\) these powers agree. This calculation optimizes only the bound established here. In particular \eqref{noiseest} integrates the absolute values of different Fourier modes, and \eqref{commest} uses only a first spatial increment.

\subsection{Convergence for general cutoff sequences}

The same proof distinguishes convergence itself from the choice of a particular power law. To see the precise small parameter, keep \(h=\varepsilon/2\) in \eqref{Rest} and observe that
\begin{equation}\label{Neps}
 N^{-1/2}h^{-(d+1)/2}
       =2^{(d+1)/2}(N\varepsilon^{d+1})^{-1/2}.
\end{equation}
For an arbitrary deterministic sequence of positive cutoffs \(\varepsilon_N\to0\) satisfying \(N\varepsilon_N^{d+1}\to\infty\), the quantity \(A_N\) thus tends to zero in every fixed moment norm. Indeed the diagonal correction tends to zero too, since its ratio to the right side of \eqref{Neps} is bounded by \(C\varepsilon_N/\sqrt N\). For any fixed distance \(\eta>0\), \eqref{pathgood} gives the event inclusion
\[
 \{E_N(T)>\eta\}\subseteq
      \{A_N>\min(\theta_T,\eta/C_T)\}.
\]
It follows that the maximum trajectory error converges to zero in probability, even when the small parameter in \eqref{Neps} has no prescribed algebraic rate. Along such sequences the same argument gives uniform convergence in probability of \(q_t-v_t\) and of the drifts in \eqref{bstab}. This last field comparison is throughout space. It can therefore also be used for bounded Lipschitz observables of particles selected after observing a realization, whenever the comparison is made to the same selected labels on the reference side.

The criterion in \eqref{Neps} has a useful interpretation. The test applied to the empirical measure at each time is the heat kernel of spatial width \(\sqrt{\varepsilon_N/2}\). Noise enters its mild equation through the gradient of that test. Decreasing the time cutoff requires control of a finer density profile and increases the noise bound. If \(N\varepsilon_N^{d+1}\) remains bounded, \eqref{Rest} no longer proves concentration of that profile by this calculation. No lower bound on the actual particle error follows from this failure of the upper estimate.

\subsection{Finite marginals and the empirical law}

We use the path-space formulation of propagation of chaos \cite{Szn}. Here the joint coupling of all labels gives a direct bound for testing any fixed marginal, with no loss in the exponent when passing from paths to their values at a common time.

\begin{proof}[Proof of Corollary~\ref{chaos}]
Let \(\mathcal C=C([0,T];\R^d)\) with the uniform distance. Equip \(\mathcal C^k\) with
\[
 d_k(x,y)=\max_{\ell\le k}\sup_{0\le t\le T}|x_\ell(t)-y_\ell(t)|.
\]
For a bounded 1-Lipschitz function \(F\) on this product and distinct labels \(i_1,\dots,i_k\), the synchronous coupling gives
\begin{align*}
 &\left|\E F(X_{i_1},\dots,X_{i_k})-
              \E F(\bar X_{i_1},\dots,\bar X_{i_k})\right|
 \le \E[E_N(T)].
\end{align*}
Each reference path is a measurable function of its own initial data and Brownian motion for the same deterministic drift, so the second expectation is integration against the tensor power of the reference path law. Take the supremum over \(F\) with \(\|F\|_\infty\le1\) and Lipschitz constant at most one. By \eqref{mainmoment} this gives the claimed bounded Lipschitz bound. This metric metrizes weak convergence on the Polish space \(\mathcal C^k\). Evaluation of the paths at any common \(t\) is 1-Lipschitz for the maximum metric on positions, and the law identification in Section~\ref{systems} yields the product density \(\rho_t^{\otimes k}\). Its comparison is uniform in \(t\).
\end{proof}

For a single test function \(f:\R^d\to\R\), the distinction between mean-field error and sampling error can be seen directly. Assume \(\|f\|_\infty\le1\) and \(|f(x)-f(y)|\le|x-y|\) for all \(x,y\in\R^d\). Then
\begin{align*}
 \langle\mu_t^N-\rho_t,f\rangle
 &=\frac1N\sum_{j=1}^N \big(f(X_j(t))-f(\bar X_j(t))\big)\\
 &\quad+\frac1N\sum_{j=1}^N
       \big(f(\bar X_j(t))-\E f(\bar X_j(t))\big).
\end{align*}
The first line has expected absolute value at most \(C_{1,T}N^{-r(\beta)}\) by the trajectory result. The second line, at a deterministic \(t\), has variance at most \(N^{-1}\) by independence. It follows that
\[
 \sup_{0\le t\le T}\E|\langle\mu_t^N-\rho_t,f\rangle|
     \le C_{1,T}N^{-r(\beta)}+N^{-1/2}.
\]
The supremum here is outside the expectation for the second contribution. The earlier uniform-in-time estimate on paired paths was obtained by controlling the Brownian convolution and has a different justification.

\paragraph{Dependence on the cutoff convention.}
A coupling estimate between the inclusive and exclusive systems follows as well. On one space use the same positions and motions to construct both cutoff systems by Proposition~\ref{well} and the reference by \eqref{ref}. By the triangle inequality their maximum uniform path distance has \(L^p\) norm at most \(2C_{p,T}N^{-r(\beta)}\) (using the larger of the two constants). This estimate concerns the joint large-\(N\) limit. The finer deterministic bound \eqref{diagunif} concerns the removal of one term \emph{on a fixed history}; it need not describe the precise path distance accumulated between two evolving systems. The following appendix explains why agreement in the joint limit does not give a meaning to the unsmoothed diagonal drift for fixed \(N\).

\appendix
\section{The self-history term at zero time cutoff}\label{self}

A short sensing delay also occurs in models of a single organism responding to its own secretion. Sengupta, van Teeffelen and L\"owen \cite[Eq.~(3)]{Sengupta} remove the most recent part of the trajectory from the heat-gradient integral and discuss the singularity as the delay vanishes. Here we examine absolute integrability along almost every Brownian path with an added absolutely continuous drift. For a fixed \(N\) the formal drift in \eqref{inc} at zero cutoff includes
\begin{equation}\label{formalself}
 \frac{\chi}{N}\int_0^t e^{-\lambda u}
                    \nabla G_u(X_i(t)-X_i(t-u))\,du .
\end{equation}
One might try to define this expression simply by putting the diagonal value of the gradient equal to zero. This addresses the single point \(u=0\). Integrability near that point is determined by the increments for \(u>0\). We give a pathwise obstruction that applies even to trajectories which already have an absolutely continuous drift. All integrals discussed below are ordinary Lebesgue integrals in the time lag.

\begin{proposition}[Diagonal time singularity]\label{diagonal}
Let \(d\ge2\) and let \(B\) be a standard \(d\)-dimensional Brownian motion. Suppose on \([0,T]\)
\[
 X(t)=X(0)+\sqrt2 B(t)+\int_0^t a(r)\,dr ,
 \qquad \int_0^T |a(r)|\,dr<\infty\quad\text{almost surely}.
\]
For almost every path and almost every \(t\in(0,T]\), for any \(0<\eta\le t\),
\begin{equation}\label{absdiv}
 \int_0^\eta e^{-\lambda u}
            |\nabla G_u(X(t)-X(t-u))|\,du=\infty .
\end{equation}
\end{proposition}
\begin{proof}
For a deterministic \(t>0\), \(\widetilde B_u=B(t)-B(t-u)\), \(0\le u\le t\), has the law of a Brownian motion indexed by \(u\). This follows from the covariance \(\min\{u,v\}\) in each coordinate and joint Gaussianity; increments over disjoint backward time intervals are independent. Applying the logarithmic time change of Lamperti \cite{Lamperti} to these increments, with time oriented towards small lags, set
\[
 Y_v=\frac{\sqrt2\,\widetilde B_{t e^{-v}}}{\sqrt{t e^{-v}}},
                 \qquad 0\le v<\infty .
\]
This centered Gaussian process has covariance \(2e^{-|v-w|/2}I_d\). It is a stationary Ornstein--Uhlenbeck process in law. We record explicitly the occupancy property we need. For the annulus \(A=\{y:1\le |y|\le2\}\) and \(p_A=\Prb(Y_0\in A)>0\), there is a deterministic sequence \(L_n\uparrow\infty\) such that
\begin{equation}\label{occupy}
 \frac{1}{L_n}\int_0^{L_n}\mathbf1_A(Y_v)\,dv\ \longrightarrow\ p_A
       \quad\text{almost surely as }n\to\infty .
\end{equation}
Indeed, as \(w\to\infty\), the Gaussian pair \((Y_0,Y_w)\) converges in law to independent variables of the same marginal law. The boundary of the annulus has zero Gaussian measure. Consequently the covariance \(k(w)\) of the two indicators tends to zero and is bounded. Stationarity gives the variance of the time average as \(2L^{-2}\int_0^L(L-w)k(w)\,dw\), which tends to zero by boundedness and Ces\`aro averaging. Choose \(L_n\uparrow\infty\) so that these variances are summable. Chebyshev and Borel--Cantelli prove \eqref{occupy}. In particular the set of occupied logarithmic times has infinite Lebesgue measure after every finite starting time.

For almost every sample path the integral of the drift has a finite derivative at almost every \(t\), and at those times
\[
 \left|\int_{t-u}^t a(r)\,dr\right|=O_t(u)=o_t(\sqrt u)
                       \qquad (u\downarrow0).
\]
The Brownian occupancy conclusion was proved with probability one for each deterministic \(t>0\). Its event is jointly measurable in \(t\) and the path (the covariance and therefore the sequence of lengths can be taken the same for every \(t\)). Fubini gives that on almost every path it holds for almost every \(t\). Intersect with the full-measure set of Lebesgue times for the drift. For such a pair of path and time, at every sufficiently large occupied \(v\), the normalized increment
\[
 z=\big(X(t)-X(t-u)\big)/\sqrt u,\qquad u=t e^{-v},
\]
lies in \(\{1/2\le |z|\le3\}\). The explicit derivative formula gives
\[
 |\nabla G_u(\sqrt u\,z)|
     =\tfrac12(4\pi)^{-d/2}u^{-(d+1)/2}|z|\,e^{-|z|^2/4}.
\]
The last spatial factor is bounded below by a strictly positive constant on this larger annulus. Changing variables in \eqref{absdiv} now gives a lower bound by a positive constant (depending on \(t,T,d,\lambda\)) times
\[
 \int_{v_0}^\infty \mathbf1_A(Y_v)e^{(d-1)v/2}\,dv
\]
for a sufficiently large \(v_0\), which may also ensure \(u\le\eta\). The occupied set has infinite measure and the weight is at least one for \(v\ge0\). This proves \eqref{absdiv}.
\end{proof}

Multiplication by \(1/N\) cannot restore absolute integrability at fixed \(N\). Proposition~\ref{diagonal} rules out the interpretation of the individual diagonal term in \eqref{formalself} as an ordinary vector-valued time integral. A compensated or distributional prescription would require its own definition and analysis. Keeping a finite sensing delay, taking the joint limit proved in Theorem~\ref{main}, and deleting the diagonal before constructing an uncut system are distinct modeling choices.

There is a corresponding elementary observation for an off-diagonal term. If two continuous paths satisfy \(X_i(t)\ne X_j(t)\) at a given time, then for all sufficiently small \(u>0\),
\[
 |X_i(t)-X_j(t-u)|\ge\tfrac12 |X_i(t)-X_j(t)|.
\]
Continuity also bounds this displacement from above locally in \(u\). The gradient formula then gives an integrable bound \(C_t u^{-d/2-1}\exp(-c_t/u)\) near zero. This does not control encounters where the separation is small over a family of paths and times, or where the two particles coincide. Obtaining estimates uniform in \(N\) for the uncut off-diagonal system is a different question. In particular \eqref{idea} cannot be used with a positive \(h\) if arbitrarily short source lags are retained. Theorem~\ref{main} proves convergence along a specified class of positive cutoffs and makes no uncut off-diagonal trajectory assertion.

\paragraph{Formalization.}
We formalized Theorem~\ref{main}, Corollary~\ref{chaos}, and Proposition~\ref{diagonal} in Lean~4 using mathlib~\cite{KSMF}. Starting from a continuum mild solution satisfying \eqref{reg}, independent initial positions with density \(\rho_0\), and independent Brownian motions independent of the initial positions, the formal proof constructs the particle and reference paths on the same probability space. For both conventions on self-history, it establishes the moment bound \eqref{mainmoment} and the tail bound \eqref{maintail}, with the parameter dependence stated in Theorem~\ref{main}. It also identifies the time marginals of the reference paths with \(\rho_t\) and proves propagation of chaos and convergence in probability under the general cutoff condition \eqref{Neps}. The declaration \texttt{ParabolicKS.theorem11\_paper} gives the main result in the form printed here, including the supremum over observation times and the non-strict threshold in the tail event.

\paragraph{Acknowledgment.}
OpenAI Codex assisted with the mathematical exposition and the Lean formalization.

\end{document}